\documentclass[a4paper, 11pt]{amsart}

\usepackage{amsmath,amssymb,enumerate,comment,amsthm,mathrsfs,mathtools}
 \usepackage{amsfonts}
 
 \usepackage{microtype}

\usepackage{amscd}
\usepackage{array}
\newcommand{\ip}[1]{\mathopen{\langle}#1\mathclose{\rangle}}
\newtheorem{Thm}{Theorem}[section]
\newtheorem{Prop}[Thm]{Proposition}

\newtheorem{Lem}[Thm]{Lemma}

\newtheorem{MThm}{Main}

\theoremstyle{definition}

\newtheorem{Rem}[Thm]{Remark}

\newcommand{\Cs}{C$^\ast$}

\newcommand{\id}{\mbox{\rm id}}
\newcommand{\rg}{\mathop{{\mathrm C}_{\mathrm r}^\ast}}

\newcommand{\vnc}{\mathop{\bar{\rtimes}}}

\newcommand{\E}{\mathrm{E}}

\newcommand{\IC}{\mathbb C}

\newcommand{\IN}{\mathbb N}
\newcommand{\IR}{\mathbb R}
\newcommand{\IT}{\mathbb T}

\newcommand{\IZ}{\mathbb Z}

\newcommand{\acts}{\curvearrowright}

\counterwithout{equation}{section}
\title[Property (T) II$_1$ factors with nontrivial fundamental groups]{Examples of property (T) II$_1$ factors with nontrivial fundamental groups}
\author{Yuhei Suzuki}

\address{Yuhei Suzuki, Department of Mathematics, Faculty of Science, Hokkaido University,
Kita 10, Nishi 8, Kita-Ku, Sapporo, Hokkaido, 060-0810, Japan}
\email{yuhei@math.sci.hokudai.ac.jp}

\begin{document}

\begin{abstract}
We give the first examples of type~$\mathrm{II}_1$ factors
with property~(T) and nontrivial fundamental groups.
Our examples are twisted group von Neumann algebras
that also admit group measure space decompositions.
The key ingredients are Kassabov's relative property~(T) theorem
and the property~(T) theorem of Ershov--Jaikin-Zapirain for noncommutative universal lattices.
Nontrivial corner isomorphisms are constructed
at the algebraic level.
The construction also yields simple monotracial \Cs-algebras
with property~(T) and nontrivial fundamental groups.
\end{abstract}
\maketitle
\section{Introduction}
Property~(T), introduced by Kazhdan for locally compact groups,
has found numerous applications throughout mathematics.
Connes and Jones \cite{CJ} formulated an intrinsic
operator-algebraic analogue of this property for finite
von Neumann algebras, capturing the rigidity of group
von Neumann algebras associated with discrete groups with property~(T).
Property~(T) has since become a central ingredient in the structural
theory of $\mathrm{II}_1$ factors, most notably in Popa's
deformation/rigidity theory \cite{Po}.

Despite these developments, the general structure of $\mathrm{II}_1$
factors with property~(T) remains far from being understood.
A celebrated theorem of Connes \cite{Co} (see also \cite[page 353]{BO}) asserts that
the fundamental group $\mathcal{F}(M)$ of a $\mathrm{II}_1$ factor
$M$ with property~(T) is necessarily countable, thereby providing
the first examples of $\mathrm{II}_1$ factors whose fundamental
groups are proper subgroups of $\IR^{\times}_{>0}$.
Whether a $\mathrm{II}_1$ factor with property~(T) can have
a nontrivial fundamental group has been a longstanding open problem\footnote{This problem is attributed to Sorin Popa in \cite{HJE}.}.

In this paper, we settle this question by
constructing $\mathrm{II}_1$ factors with property~(T)
and nontrivial fundamental groups.
Our work is also motivated by the structural theory of
type~$\mathrm{III}$ factors.
In unpublished work, Okayasu, Ozawa, and Tomatsu introduced
a notion of property~(T) for type~$\mathrm{III}$ factors
and developed its basic theory.
In particular, they showed that a $\mathrm{II}_1$ factor
with property~(T) and nontrivial fundamental group gives rise,
via a crossed product construction, to a type~$\mathrm{III}$
factor with property~(T).
Our result thus provides a basis for further developments
in the theory of property~(T) for type~$\mathrm{III}$ factors.

\begin{MThm}
For every $x\in\mathbb{Q}_{>0}$, there exists a $\mathrm{II}_1$ factor
$M$ with property~(T) and separable predual satisfying
$x\in\mathcal{F}(M)$.
\end{MThm}
Our theorem raises the following further questions.

\begin{enumerate}
    \item Does there exist a $\mathrm{II}_1$ factor with
    property~(T) whose fundamental group is not finitely generated?

    \item Does there exist a $\mathrm{II}_1$ factor with
    property~(T) whose fundamental group contains an irrational number?
\end{enumerate}
For basic facts on property (T) and von Neumann algebras, we refer the reader to the book \cite{BO}.

\section{Ingredients}\label{sec:ing}
\subsection{Ring and modules}
Let $k$ be a field of prime order.
This assumption ensures the existence of an embedding
of the additive group of $k$ into $\IT$.
Set \[A:=\bigoplus_{n\in \IZ} k,\quad B:=\bigoplus_{n\leq -1} k,\quad C:= A\oplus B.\]
Note that they are $k$-vector spaces, hence are countable torsion abelian groups.
We identify $B$ with $A/\bigoplus_{n \geq 0} k$ in the obvious way.
Write $q \colon A \rightarrow B$ for the quotient map.
Write $\sigma \in {\rm Aut}(A)$ for the shift automorphism: $\sigma(\delta_n):=\delta_{n+1}; n\in \IZ$.
Write $\bar{\sigma}\colon B\rightarrow B$ for the linear map induced by $\sigma$.

We next define a suitable finitely generated unital subring $R$ of ${\rm End}_k(C)$.
Define $r, s, t\in {\rm End}_k(C)$ to be
\[r(a, b):=(\sigma(a), \bar{\sigma}(b)), \quad s(a, b):=(\sigma^{-1}(a), 0), \quad t(a, b):= (0, q(a)) \quad {\rm for~}a\in A, b\in B.\]
We define $R \subset {\rm End}_k(C)$ to be the subring generated by $r, s, t,$ and the unit $1$.
We regard $C$ as a left $R$-module in the obvious way.

We first observe the following properties of $R$ and $C$.
\begin{Lem}\label{Lem:RC}
\begin{enumerate}\upshape
\item The element $r$ is central in $R$.
\item The left $R$-module $C$ is generated by $(\delta_0, 0)$.
\item The map $r\colon C \rightarrow C$ is surjective, and $\ker(r)=k(0, \delta_{-1})$.
\item For any $u\in R \setminus \{0\}$, $\dim_k u(C)=\infty$.
\end{enumerate}
\end{Lem}
\begin{proof}
The first three statements are routine.
We only prove the last statement.
 Since $q\sigma=\bar{\sigma}q$, with respect to the decomposition $C=A\oplus B$, every element $u\in R$ is of the form
\[
u=\begin{pmatrix}
P(\sigma) & 0\\
q\circ Q(\sigma) & H(\bar{\sigma})
\end{pmatrix},
\]
where $P,Q\in k[X,X^{-1}]$ and $H\in k[X]$.
Observe that for any $0 \neq P\in k[X,X^{-1}]$,
 $P(\sigma)$ has infinite rank.
Indeed, one has $P(\sigma)\delta_n \neq 0$ for all $n\in \IZ$,
and for a sufficiently large $N \in \IN$, the vectors $P(\sigma)\delta_{nN}; n\in \IZ$
have mutually disjoint supports, and hence they are linearly independent.
The same argument, using the canonical basis vectors with sufficiently negative indices $n$, shows that $q\circ Q(\sigma)$ and $H(\bar{\sigma})$ have infinite rank
whenever $Q\neq 0$ and $H\neq 0$, respectively.
\end{proof}
Note that $\{e_n:=(\delta_n, 0), f_m:=(0, \delta_m): n\in \IZ, m\leq -1\}$ forms a basis of $C$ over $k$.
Write $C^\vee:=\mathrm{Hom}_k(C, k)$.
We regard $C^\vee$ as a right $R$-module by $(\omega u)(c):=\omega(uc)$ for $\omega \in C^\vee, u\in R, c\in C$.
Define $e_n^\ast \in C^\vee$ to be 
\[e_n^\ast(e_l) := \delta_{n, l}, \quad e_n^\ast(f_m):=0\quad {\rm for~}l\in \IZ, m\leq -1.\]
We define $f_m^\ast \in C^\vee$ analogously.
Then define
\[{}^{\rm t}C:= \mathrm{span}_k\{e_n^\ast, f_m^\ast: n\in \IZ, m\leq -1\}\subset C^\vee.\]

The following lemma is again straightforward.
\begin{Lem}\label{Lem:tC}
\begin{itemize}
\item 
${}^{\rm t}C$ is a right $R$-submodule of $C^\vee$.
\item As a right $R$-module, ${}^{\rm t}C$ is generated by $f_{-1}^\ast$.
\item For any $\omega \in C^\vee$, $\omega r\in {}^{\rm t}C$ implies $\omega \in {}^{\rm t}C$.
\end{itemize}
\end{Lem}

\subsection{Elementary linear groups, semidirect products, and property (T)}
We fix $d \geq 3$.
Let $\E_d(R)$ denote the elementary linear group of degree $d$ over $R$;
that is, the subgroup of $\mathrm{GL}_d(R)$ generated by $I+ u e_{i, j}$; $u\in R$, $i \neq j$,
where $e_{i, j}\in \mathrm{M}_d(R)$ denotes the standard matrix unit.
Define $V:=C^d$, ${}^{\rm t}V:= ({}^{\rm t}C)^d$.
Here we regard elements of $V$ as column vectors
and those of ${}^{\rm t}V$ as row vectors.
We define a $k$-bilinear map
\[\ip{\bullet, \bullet}\colon {}^{\rm t}V \times V \rightarrow k\]
to be $\ip{\omega, v}:=\sum_{i=1}^d \omega_i(v_i)$.
Since $C$ is a left $R$-module, we have a natural action $\E_d(R)\acts V$ by group automorphisms.
We define the left action $\E_d(R) \acts {}^{\rm t}V$ to be $g\omega := \omega g^{-1}$.
With this left action, the pairing is $\E_d(R)$-invariant:
$\ip{g\omega, gv}=\ip{\omega, v}$.
Set
\[\Gamma:={}^{\rm t}V \rtimes \E_d(R), \quad \Lambda:= ({}^{\rm t}V \oplus V)\rtimes \E_d(R).\]

The following observations are easy consequences of \cite{Ka} and \cite{EJ}.
\begin{Lem}\label{Lem:relT}
Let $R_0$ be a finitely generated unital ring.
Let $W$ be a cyclic left $R_0$-module.
Then the pair $(W^d \rtimes \E_d(R_0), W^d)$ has relative property (T).
The right module analogue also holds.
\end{Lem}
\begin{proof}
We first consider the left module case.
By a theorem of Kassabov \cite[Theorem~2.9(a)]{Ka},
the pair $(R_0^d\rtimes \E_d(R_0),R_0^d)$
has relative property~(T).
Since $W$ is cyclic, there is a left $R_0$-linear surjection $R_0 \rightarrow W$.
This induces a quotient map $R_0^d \rtimes \E_d(R_0) \rightarrow W^d \rtimes \E_d(R_0)$.
As relative property~(T) passes to quotient pairs, this proves the claim.

The right module case follows by considering
the opposite ring $R_0^{\mathrm{op}}$.
\end{proof}
\begin{Prop}\label{Prop:T}
Let $W$ and $R_0$ be as in Lemma~\ref{Lem:relT}.
Then $W^d\rtimes \E_d(R_0)$ has property~(T).
Consequently, $\Lambda$ has property~(T).
\end{Prop}

\begin{proof}
Recall that a group $G$ has property~(T)
if $(G,N)$ has relative property~(T)
and $G/N$ has property~(T) for some
normal subgroup $N\trianglelefteq G$ (see \cite[Remark~1.7.7]{BHV}).
Thus, by Lemma~\ref{Lem:relT} and the theorem of
Ershov and Jaikin-Zapirain \cite[Theorem~1.1]{EJ},
the group $W^d\rtimes\E_d(R_0)$ has property~(T).
Again by Lemma~\ref{Lem:relT} and the inclusion
${}^{\rm t}V\rtimes\E_d(R)\subset\Lambda$,
the pair $(\Lambda,{}^{\rm t}V)$ has relative property~(T).
Since the quotient
$\Lambda/{}^{\rm t}V\cong V\rtimes\E_d(R)$
has property~(T), so does $\Lambda$.
\end{proof}

\section{Construction}\label{sec:const}
We first construct our factors as group measure
space factors and then identify them with twisted
group von Neumann algebras to establish property~(T).
The self-similarity of the underlying group actions
yields nontrivial elements of their fundamental groups.

Let $K:=\widehat{V}$, the Pontryagin dual of the additive group $V$.
Since $V$ is a $k$-vector space and $k$ is a prime field, we have an identification
of $K$ with $V^\vee:=\mathrm{Hom}_k(V, k)$ via a group embedding $\iota_k \colon k\rightarrow \IT$.
This identification also gives an action $\E_d(R) \acts K$ by group automorphisms
given by $g\cdot x:= x \circ g^{-1}$ for $g\in \E_d(R)$, $x\in K$.
With this identification, we have a dense inclusion ${}^{\rm t}V \subset K$.
We equip $K$ with the Haar probability measure.
Consider the action $\Gamma \acts K$
given by
\[(\omega, g)\cdot x:=\omega+g\cdot x.\]
Note that the same formula defines the extended action $K\rtimes \E_d(R) \acts K$.
Clearly these actions preserve the Haar measure.
Now, the desired II$_1$ factor is given by $M:=L^\infty(K)\vnc \Gamma$.
Indeed, $M$ is a II$_1$ factor by the following lemma.
\begin{Lem}
The action $\Gamma \acts K$ is ergodic and essentially free.
\end{Lem}
\begin{proof}
The translation action ${}^{\rm t}V \acts K$ is already ergodic
by the density of ${}^{\rm t}V$ in $K$.
Since this action is clearly free,
it suffices to show that the fixed point set of each element
$(\omega,g)$ with $g\neq 1$ has measure zero.
If there is no fixed point, there is nothing to prove.
Otherwise, take a fixed point $x\in K$.
Then we have $\omega=(1-g)x$,
so that $(\omega, g)=(x, 1)(0, g)(x, 1)^{-1}$ in $K\rtimes \E_d(R)$.
Thus the fixed point set of $(\omega, g)$ is a translate of that of $(0, g)$.

Hence it suffices to show that the restricted action $\E_d(R) \acts K$ is essentially free.
Take $g\in \E_d(R)\setminus \{1\}$. Observe that the fixed point set of $g$ in $K$
is precisely the annihilator of $(1- g^{-1})(V) \subset V$.
Pick $1\leq i,j\leq d$ with $u:=(1-g^{-1})_{i,j}\neq 0$.
Write $p_i\colon V\rightarrow C$ for the $i$th coordinate projection.
Then we have $p_i((1-g^{-1})(V))\supset u(C)$.
By Lemma \ref{Lem:RC}, $u(C)$ is infinite, and hence so is $(1-g^{-1})(V)$.
Thus, the fixed point set of $g$ in $K$ is a closed subgroup of infinite index in $K$.
It therefore has Haar measure zero.
\end{proof}
Proposition \ref{Prop:T}, the next proposition, and the theorem of Connes and Jones \cite[Theorem 2]{CJ} show that $M$ has property (T).

For a discrete group $\Upsilon$ and a normalized $\IT$-valued $2$-cocycle $\eta$ on $\Upsilon$,
we write $\IC[\Upsilon;\eta]$ and $L(\Upsilon;\eta)$
for the associated twisted group algebra and twisted group von Neumann algebra, respectively.
\begin{Prop}\label{Prop:twisted}
The map $\Omega\colon\Lambda\times\Lambda\rightarrow\IT$ defined by
\[\Omega((\omega,v,g),(\mu,w,h)):=\iota_k(-\ip{\omega,gw})\]
is a normalized $\IT$-valued $2$-cocycle on $\Lambda$.
Moreover, there is an isomorphism $L(\Lambda;\Omega)\cong M$.
\end{Prop}
\begin{proof}
Since the pairing is $k$-bilinear and $\E_d(R)$-invariant,
a routine calculation shows that $\Omega$ is a normalized $2$-cocycle.
For $v\in V$, define $\widehat{v}\in L^\infty(K)$ to be $\widehat{v}(x):=\iota_k(x(v))$.
For $(\omega,g)\in\Gamma$, let $u_{\omega,g} \in M$ denote the
canonical implementing unitary element. Observe that
\[\widehat{v}\circ(\omega,g)^{-1}=\iota_k(-\ip{\omega,gv})\widehat{gv}.\]
For $\alpha=(\omega,v,g)\in\Lambda$, set $U_\alpha:=\widehat{v} \cdot u_{\omega,g}$.
Then $U_\alpha U_\beta=\Omega(\alpha,\beta)U_{\alpha\beta}$.
Hence the map $\alpha\mapsto U_\alpha$ induces a
$\ast$-homomorphism from $\IC[\Lambda;\Omega]$ to $M$.
Its range is weakly dense, since the characters $\widehat{v}$ generate
$L^\infty(K)$ as a von Neumann algebra and the range contains all implementing unitary elements of $\Gamma$.
Let $\mathrm{E}\colon M\rightarrow L^\infty(K)$ be the canonical
conditional expectation.
Note that the tracial state $\tau_M$ on $M$ is given by
composing $\mathrm{E}$ with integration against Haar measure.
If $(\omega,g)\neq(0,1)$, then $\mathrm{E}(U_\alpha)=0$, hence $\tau_M(U_{\alpha})=0$.
If $(\omega,g)=(0,1)$ and $v\neq0$, then
$\tau_M(U_\alpha)=\int_K \widehat{v}(x)\,dx=0$.
Thus the homomorphism preserves the canonical traces,
and hence extends to the desired isomorphism.
\end{proof}
\section{Self-similarity}
We now prove the following theorem.
This implies the Main Theorem by taking suitable (finitely many) tensor products of these factors.
\begin{Thm}
Let $M$ be as constructed above. Put $p:=|k|$.
Then $p^{-d} \in \mathcal{F}(M)$.
\end{Thm}
\begin{proof}
Let $\mathrm{L}_r \in \mathrm{End}_k(V)$ denote the left action of $r$ on $V$.
By Lemma \ref{Lem:RC},
$\mathrm{L}_r$ is surjective and $|\ker(\mathrm{L}_r)|=p^d$.
Since $r$ is central in $R$, $\mathrm{L}_r$ commutes with the action of $\E_d(R)$.
Thus the dual map $\mathrm{L}_r^\ast\colon K\rightarrow K$
is $\E_d(R)$-equivariant and injective,
and its image $J$ is a clopen subgroup of $K$ with $[K:J]=p^d$.
Hence $\mathrm{L}_r^\ast$ defines an $\E_d(R)$-equivariant
topological group isomorphism $f\colon K\rightarrow J$.
We equip $J$ with its Haar probability measure.
Let $e:=\chi_J\in L^\infty(K)$ and note that $\tau_M(e)=p^{-d}$.
Since the $\Gamma$-action permutes the cosets of $J$,
we have a canonical isomorphism
$eMe\cong L^\infty(J)\vnc\Gamma_J$,
where $\Gamma_J=\{(\omega, g)\in\Gamma:\omega \in J\}$
denotes the setwise stabilizer of $J$ in $\Gamma$.

By Lemma \ref{Lem:tC}, we have ${}^{\rm t}V\cap J=f({}^{\rm t}V)$.
Thus $f$ restricts to an $\E_d(R)$-equivariant group isomorphism
from ${}^{\rm t}V$ onto ${}^{\rm t}V\cap J$.
It follows that $\Gamma_J=f({}^{\rm t}V)\rtimes\E_d(R)$.
Moreover, $f$ induces a group isomorphism
$\tilde{f}:=f\rtimes\id_{\E_d(R)}\colon\Gamma\rightarrow\Gamma_J$.
Together, $f$ and $\tilde{f}$ implement a conjugacy
between the probability measure preserving actions
$\Gamma\acts K$ and $\Gamma_J\acts J$.
Consequently, we obtain
\[eMe\cong L^\infty(J)\vnc\Gamma_J
\cong L^\infty(K)\vnc\Gamma=M,\]
which proves that $p^{-d}\in\mathcal{F}(M)$.\end{proof}

\begin{Rem}
Our construction also works at the topological level.
In fact, the reduced crossed product \Cs-algebra $D:=C(K)\rtimes_r\Gamma$
is simple and monotracial.
Indeed, the density of ${}^{\rm t}V$ in $K$ implies that
the action $\Gamma\acts K$ is minimal and uniquely ergodic.
Moreover, the action is essentially free with respect to Haar measure
and hence topologically free.
Thus simplicity follows from \cite[Corollary, page 122]{AS},
while monotraciality follows from \cite[Corollary~2.8]{KTT}.
Since $J$ is clopen in $K$, we have $e\in D$,
and the above isomorphism $eMe\cong M$ restricts to
$eDe\cong D$.
In particular, the fundamental group of $D$ contains $p^d$.
The proof of Proposition~\ref{Prop:twisted}
also yields a canonical isomorphism
$D\cong \rg(\Lambda;\Omega)$.
Since $\Lambda$ has property~(T), applying the argument of
Connes--Jones \cite{CJ} to Hilbert $D$-bimodules
shows that $D$ has property~(T) in Bekka's sense \cite{Be}.
\end{Rem}
\subsection*{Acknowledgements}
I would like to thank Reiji Tomatsu for sharing with me, many years ago, his unpublished joint work with Okayasu and Ozawa on property (T) for type III factors.
This motivated the present work.
\subsection*{Funding}
The author was supported by JSPS KAKENHI Grant-in-Aid for Scientific Research (C) 26K06820
and the Distinguished Researcher Grant of Hokkaido University.
\subsection*{AI statement}
The main theorem was obtained through discussions with ChatGPT
(Plus plan,  high reasoning effort, accessed through a one-month free trial).
In particular, the idea of applying the results of \cite{Ka} and \cite{EJ}
was suggested by ChatGPT.
AI tools were also used for language editing.
The author reorganized the proof, wrote the exposition,
independently verified and streamlined all the arguments,
and takes full responsibility for the content of this paper.


\small
\begin{thebibliography}{99}
\bibitem{AS}
R.~J. Archbold and J.~S. Spielberg,
\textit{Topologically free actions and ideals in discrete $C^\ast$-dynamical systems}.
Proc. Edinburgh Math. Soc. (2) \textbf{37} (1994), 119--124.
\bibitem{Be}B. Bekka, \textit{Property (T) for \Cs-algebras.} Bull.~ London Math.~ Soc. {\bf 38} (2006), no. 5, 857--867.
\bibitem{BHV}
B.~Bekka, P.~de la Harpe and A.~Valette,
\textit{Kazhdan's property (T)}.
New Mathematical Monographs, 11.
Cambridge University Press, Cambridge, 2008.
\bibitem{BO}N.~P.~Brown, N.~Ozawa, {\it \Cs-algebras and finite-dimensional approximations}, Graduate Studies in Mathematics {\bf 88}, American Mathematical Society, Providence, RI, 2008.
\bibitem{Co}
A.~Connes,
\textit{A factor of type $\mathrm{II}_1$ with countable
fundamental group},
J. Operator Theory \textbf{4} (1980), 151--153.
\bibitem{CJ}
A.~Connes, V.~Jones,
\textit{Property T for von Neumann algebras},
Bull. London Math. Soc. \textbf{17} (1985), 57--62.
\bibitem{EJ} M. Ershov, A. Jaikin-Zapirain,
{\it Property (T) for noncommutative universal lattices.}
Invent. Math. {\bf 179} (2010), 303--347.
\bibitem{HJE}
B.~Hayes, D.~Jekel and S.~Kunnawalkam Elayavalli,
\textit{Property (T) and strong $1$-boundedness for von Neumann algebras}.
J. Inst. Math. Jussieu \textbf{25} (2026), 2999--3032.
\bibitem{Ka}M. Kassabov, \textit{Universal lattices and unbounded rank expanders.} Invent.~ Math.~ {\bf 170} (2007), 297--326.
\bibitem{KTT}
S.~Kawamura, H.~Takemoto and J.~Tomiyama,
\textit{State extensions in transformation group $C^*$-algebras}.
Acta Sci. Math. (Szeged) \textbf{54} (1990), 191--200.
\bibitem{Po}
S.~Popa,
\textit{Deformation and rigidity for group actions and
von Neumann algebras},
International Congress of Mathematicians, Vol.~I,
Eur. Math. Soc., Z\"urich, 2007, 445--477.
\end{thebibliography}
\end{document}